\documentclass[12pt]{article}
\usepackage{amsmath}
\usepackage{amssymb}
\usepackage{amsthm}
\usepackage{graphicx}
\usepackage{natbib}
\usepackage{epsfig}
\usepackage{color}
\usepackage{authblk}
\usepackage{eurosym} % para el euro

\newtheorem{theorem}{Theorem}[section]
\newtheorem{proposition}[theorem]{Proposition}
\newtheorem{lemma}[theorem]{Lemma}
\newtheorem{corollary}[theorem]{Corollary}
\newtheorem{definition}[theorem]{Definition}
\newtheorem{example}[theorem]{Example}

\newcommand{\R}{\mathbb R}

\title{A joint bidirectional stochastic order with an application to index funds}

\author{Mar\'{\i}a Concepci\'on L\'opez-D\'{\i}az$^a\footnote{Corresponding author}$\!, Miguel L\'opez-D\'{\i}az$^b$\!\!, Julio Mulero$^c$}

\affil{\small $^a$Departamento de Matem\'aticas, Universidad de
Oviedo.
C/Leopoldo Calvo Sotelo 18. E-33007 Oviedo, Spain. e-mail: cld@uniovi.es\\
$^b$Departamento de Estad\'{\i}stica e I.O. y D.M., Universidad de
Oviedo. C/Leopoldo Calvo Sotelo 18. E-33007 Oviedo, Spain. e-mail: mld@uniovi.es\\
$^c$Departamento de Matemáticas, Universidad de
Alicante. Facultad de Ciencias, Apartado de correos 99. 03080
Alicante, Spain.  e-mail: julio.mulero@ua.es
}

\begin{document}

\date{}

\maketitle

%esto pone un cuadrado al final de la demostracion
%\newenvironment{proof}{\emph{Proof.}} {\quad \hfill $\blacksquare$ \newline}

\begin{abstract} 
Joint stochastic orders were introduced to compare random variables, using not only the marginal distributions of those variables, but also the dependence between them. In this respect, joint orders could offer more trustworthy results than the corresponding stochastic orders.
In this manuscript, we introduce a bivariate characterization of
the univariate bidirectional stochastic order, that is, a joint bidirectional order. The new ordering is analyzed in detail. Among other results, we provide characterizations of the joint order based on a non-stochastic partial order on the usual plane. Conditions on the copula of a bivariate random vector, which imply the joint bidirectional  stochastic order whenever the bidirectional order is satisfied, are also stated. Finally, the interpretation of the bidirectional order in terms of the concentration of probability around the origin motivates practical applications, such as the comparison of tracking errors in financial markets, where returns closer to a reference index are preferred.

\vspace*{1cm}
\end{abstract}

\section{Introduction}

Stochastic orders aim to compare probability distributions according to a prescribed criterion. Numerous comparison criteria have been introduced in the literature, including location, variability, dispersion, dependence, majorization and magnitude, among many others.

Univariate stochastic orders compare probabilities on the real line. A drawback of univariate stochastic orders is that they do not consider possible dependences between the random variables to be compared. To overcome this limitation, Shanthikumar and Yao (1991) introduced the so-called joint stochastic orders, which provide bivariate characterizations of several well-known univariate stochastic orders by incorporating the dependence structure of the random variables. When the variables are independent, the corresponding joint and univariate orders coincide.

Joint stochastic orders have proved useful in a variety of contexts. For example, they have been applied to the ranking of random utility models in social sciences (Belzunce \textit{et al.}, 2007), the optimal allocation of dependent redundant components in reliability (Belzunce et al., 2011), portfolio allocation problems (Li and You, 2014), and the comparison of dependent asset returns through stochastic dominance criteria (Belzunce and Martínez-Riquelme, 2023).

The aim of this paper is to introduce a joint version of the bidirectional stochastic order. The bidirectional stochastic order, originally introduced by M\"uller (1998) under the name of \emph{$t$-dispersal} for $t=0$, can be interpreted as an order of concentration around a reference value, which, without loss of generality, may be taken to be the origin. A detailed study of this order was carried out by López-Díaz (2010), while a statistical test was proposed in López-Díaz (2011).

This interpretation makes the bidirectional stochastic order particularly attractive in many practical situations where deviations from a target value are relevant. In quality control, it allows the comparison of manufacturing processes according to their ability to produce measurements closer to a prescribed specification. In medicine and pharmacology, it can be used to compare treatments according to how well they maintain a biological variable around a desired therapeutic level. Similar situations arise in finance, where tracking errors measure deviations of asset returns from a benchmark index, so that a distribution more concentrated around zero corresponds to a more accurate replication of the benchmark. Other examples include calibration and control problems in engineering, prediction errors in forecasting, and estimation errors in statistics, where concentration around zero is naturally associated with better performance. In all these situations, the univariate comparison only involves the marginal
behaviour of the deviations. However, when both quantities are observed
simultaneously, they are frequently dependent, and this dependence often contains
relevant information. For instance, one may ask how often one of them exceeds the
other in absolute value, a question which requires their joint distribution. The
joint bidirectional stochastic order introduced in this paper extends the
bidirectional order to this setting, leading to inequalities of the form
$P(|X|>|Y|+c)\leq P(|Y|>|X|+c)$ for any $c\geq 0$. In this way, incorporating the
dependence structure into the comparison yields more informative and reliable
conclusions than those obtained from the univariate order alone.

The remainder of the paper is organized as follows. Section~2 contains the necessary preliminaries. In Section~3, we introduce and study the joint bidirectional stochastic order. Finally, Section~4 presents a financial application in which the proposed order is used to compare the tracking errors of exchange-traded funds with respect to a benchmark index.

\section{Preliminaries}

A stochastic order is a pre-order relation on a set of probabilities associated with a measurable space, that is, a binary relation on a set of probabilities, which satisfies the reflexive and transitive properties. Roughly speaking, a stochastic order tries to order probabilities in accordance with a certain criterion.
The reader is referred, for instance, to the books \cite{MuSto02}, \cite{ShaSha07} and \cite{BelRiMu16} for an introduction to the theory of stochastic orders.

Given a random variable $X$, $F_X$ will denote its distribution function and $P_X$ the probability induced by $X$. By $F^{-1}_X$, we will indicate the quantile function of $X$, that is, $F^{-1}_X:(0,1)\rightarrow \mathbb R$, with $F^{-1}_X(u)=\inf\{x\in \mathbb R \mid F_X(x)\geq u\}$, for any $u\in(0,1)$.

The bidirectional stochastic order can be defined by means of random variables as follows. For any $a\in\mathbb R$, $a_+$ will denote the positive part of $a$, and $a_-$ the negative part, thus, $a_+ = \max\{a,0\}$ and $a_- = \max\{-a,0\}$. Let $X$ and $Y$ be two random variables, it is said that $X$ is less than $Y$ in the bidirectional stochastic order, denoted by $X\preceq_{\textup{bd}}Y$, when $X_+\preceq_{\textup{st}}Y_+$ and $X_-\preceq_{\textup{st}}Y_-$ hold simultaneously, where $\preceq_{\textup{st}}$ denotes the usual stochastic order.

Some characterizations of the bidirectional stochastic order are stated in \cite{Lo10}. Thus, $X\preceq_{\textup{bd}}Y$ if, and only if, $F_X-F_Y$ pivots on 0, that
is, $X\preceq_{\textup{bd}}Y$ if, and only if, $F_X(x)\leq F_Y(x)$ for all $x < 0$; and $F_X(x)\geq F_Y(x)$ for all $x\geq 0$. As a consequence, $X\preceq_{\textup{bd}}Y$ if, and only if, in any interval of the set $\{(-\infty,-t),(t,\infty)\mid t\geq 0\}$, the random variable $Y$ deposits at least as much
probability as the random variable $X$. Therefore, $X\preceq_{\textup{bd}}Y$ if, and only if, in
any interval containing the point 0, the random variable $X$ induces at least as much probability as the random variable $Y$. Roughly speaking, $Y$ deposits
``more probability'' on the tails outside of the interval.

The bidirectional stochastic order can be seen as an order in concentration of probability around the point 0. This meaning of the order leads to applications as those developed in \cite{Lo10} or in \cite{Lo11} in relation to quality control theory or medicine. For instance, with respect to
quality control theory, sometimes certain items need to have a specific measure, say $m$. If $X$ and $Y$ stand for the measure of those items produced with two different processes, $X-m\preceq_{\textup{bd}}Y-m$ means that the process associated
with $X$ produces items with a more accurate measure. Regarding medicine, if $X$ and $Y$ denote the blood concentration of a certain substance with two treatments, and $m$ is the desirable concentration, $X-m\preceq_{\textup{bd}}Y-m$ means that the treatment of $X$ produces more ``regular'' values of the concentration around $m$.

The following stochastic orders will appear throughout the paper.

Let $X$ and $Y$ be two random variables, $X$ is said to be smaller than
$Y$ in the usual stochastic ordering, if $E[\phi(X)]\leq E[\phi(Y)]$ for all increasing mappings $\phi:\mathbb R\rightarrow\mathbb R$ such that the expectations exist; or,  equivalently, if $F_X(x)\geq F_Y(x)$ for any $x\in\mathbb R$.  It will be denoted by $X\preceq_{\textup{st}}Y$. 

 The joint usual stochastic order was introduced in \cite{ShaYao91} as a bivariate characterization of the usual stochastic order. Roughly speaking, it serves the same purpose as the usual stochastic order, but takes into account the dependence structure of the random variables. In \cite{ShaYao91}, it is proved that the joint usual stochastic order is stronger than the usual stochastic order, and that both orders are equivalent when the random variables are independent.

Given a mapping $g:\mathbb R^2\rightarrow\mathbb R$, let $\Delta g:\mathbb R^2\rightarrow\mathbb R$ be defined as
\[
\Delta g(x,y)=g(x,y)-g(y,x),\quad\text{for any }(x,y)\in\mathbb R^2 .
\]
Notice that $\Delta g(x,y)=-\Delta g(y,x)$ for any $(x,y)\in\mathbb R^2$. Let $(X,Y)$ be a bivariate random vector and let $\mathcal{D}_{\textup{st:j}}$ be the class of mappings
\[
\mathcal{D}_{\textup{st:j}} = \{g:\mathbb{R}^2\rightarrow\mathbb{R} \ \mid \ \Delta g(x,y)\text{ is increasing in }x\in\mathbb R,\text{ for any }y\in\mathbb R\}.
\]
It is said that $X$ is smaller than $Y$ in the joint usual stochastic order if
\[
E[g(X,Y)]\leq E[g(Y,X)],
\]
for any $g\in \mathcal{D}_{\textup{st:j}}$ such that the expectations exist. It will be denoted by $X\preceq_{\textup{st:j}}Y$.

The dependence structure of a random vector is determined by its copula. Given a bivariate random vector $(X,Y)$, $F_{(X,Y)}$ will stand for the joint distribution function of $(X,Y)$. Recall that a copula of $(X,Y)$ is any mapping $C : [0,1]^2\rightarrow [0,1]$ such that $F_{(X,Y)}(x,y)=C(F_X(x),F_Y(y))$ for any $(x,y)\in\mathbb R^2$, where $F_X$ and $F_Y$ denote the distribution functions of $X$ and $Y$, respectively. Moreover, a copula $C$ is said to be symmetric (also called exchangeable),
if $C(u,v) = C(v,u)$ for any $(u,v)\in [0,1]^2$. The reader is referred, for instance, to \cite{Cheetal04} and \cite{Nel06}, for an introduction to the theory of copulas. 

In the present manuscript, we provide characterizations of the joint bidirectional stochastic order based on a non-stochastic order defined on $\R^2$. Let us recall some concepts related to partially ordered sets.

A partial order $\preceq$ on a set $\mathcal X$ is a binary relation on $\mathcal X$ which satisfies the reflexive, transitive and antisymmetric property. The pair $(\mathcal X,\preceq)$ is said to be a partially ordered set (poset).
Given a partial order $\preceq$ on a set $\mathcal X$, $\mathcal F^\preceq$ will stand for the class of $\preceq$--preserving mappings, that is,
\[
\mathcal F^\preceq=\{f:\mathcal X \rightarrow \mathbb{R} \mid x\preceq y\text{ implies } f(x)\leq f(y),\text{ with }x,y\in\mathcal X\}.
\]
A subset $\mathcal U\subset \mathcal X$ is said to be an upper set with respect to the partial order $\preceq$ if, given $x_1,x_2\in\mathcal X$ with $x_1\in\mathcal U$ and $x_1\preceq x_2$, then $x_2\in\mathcal U$.

The dual of a partial order $\preceq$ on a set $\mathcal X$ is the partial order $\preceq^d$ on $\mathcal X$ given by $x\preceq^d y$ when $y\preceq x$, with $x,y\in \mathcal X$.

Let $\preceq_{\mathcal X}$ be a partial order on $\mathcal X$ and $\preceq_{\mathcal Y}$ a partial order on $\mathcal Y$. The partial
order $\preceq_{\mathcal X\times\mathcal Y}$ on $\mathcal X\times\mathcal Y$, given by $(x_1,y_1)\preceq_{\mathcal X\times\mathcal Y} (x_2,y_2)$ when $x_1 \preceq_{\mathcal X} x_2$ and  $y_1 \preceq_{\mathcal Y} y_2$, is said to be the componentwise order or product order of $\preceq_{\mathcal X}$ and $\preceq_{\mathcal Y}$.

The reader is referred, for instance, to \cite{NeKi98} and
\cite{Sch03} for an introduction to the theory of ordered sets.

Throughout the paper, the symbol $\sim_{\textup{st}}$ will stand for the equality in distribution. Moreover, increasing will mean non-decreasing, and decreasing will mean non-increasing.

\section{Main results}

In this section, a joint bidirectional stochastic order is introduced. Main results of the new joint order are developed.

Consider $\mathcal{D}_{\textup{bd:j}}$ the class of mappings given by
\begin{multline}
\mathcal{D}_{\textup{bd:j}} = \{g:\mathbb{R}^2\rightarrow\mathbb{R} \ \mid \\
\begin{array}{c}
i)\text{ }\Delta g(x,y)\text{ is increasing in }x\in[0,+\infty)\text{ for any }y\in\mathbb R,\\
ii)\text{ }\Delta g(x,y)\text{ is decreasing in }x\in(-\infty,0]\text{ for any }y\in\mathbb R\}.
\end{array}
\end{multline}

 It is interesting to notice that given $g\in \mathcal{D}_{\textup{bd:j}}$ and any $y\in\mathbb R$, the mapping
$x\mapsto \Delta g(x,y)$ increases when $x$ ``moves away'' from the origin, and decreases when $x$ ``concentrates'' on the origin. Notice that this is an underlying idea of the comparison of random variables with the bidirectional ordering. A random variable tends to be greater in the bidirectional order when it is more likely to assume values ``distant'' from the origin.
 
 The joint bidirectional order is defined as follows.
 
 \begin{definition}\label{definition}
 Let $(X,Y)$ be a bivariate random vector. It will be said that
$X$ is less than $Y$ in the joint bidirectional stochastic order, if 
\[
E[g(X,Y)]\leq E[g(Y,X)],
\]
for any $g\in \mathcal{D}_{\textup{bd:j}}$ such that the expectations exist. It will be denoted by $X\preceq_{\textup{bd:j}}Y$.
 \end{definition}

Next we show that the joint bidirectional stochastic order implies the bidirectional stochastic order.

 \begin{lemma}\label{extension}
Let $f:\mathbb R\rightarrow \mathbb R$ be a mapping such that $f$ is increasing in $(0,+\infty)$, decreasing in $(-\infty,0)$ and with a minimum at the point 0. Let $g:\mathbb R^2\rightarrow \mathbb R$
with $g(x,y)=f(x)$ for any $(x,y)\in\mathbb R^2$. Then $g\in\mathcal{D}_{\textup{bd:j}}$.
 \end{lemma}
 
 \begin{proof}
Let $y\in\mathbb R$, notice that the mapping $x\mapsto \Delta g(x,y)=g(x,y)-g(y,x)=f(x)-f(y)$ is increasing in $x\in[0,+\infty)$ and decreasing in $x\in(-\infty,0]$.
 \end{proof}

 \begin{proposition}\label{bdjimpliesbd}
Let $(X,Y)$ be a bivariate random vector. If $X\preceq_{\textup{bd:j}}Y$, then  $X\preceq_{\textup{bd}}Y$.
 \end{proposition}
 
 \begin{proof}
In accordance with Proposition 5 of \cite{Lo10}, the class of
mappings $\mathcal G =  \{f:\mathbb R\rightarrow \mathbb R\mid f$ is bounded, increasing in $(0,\infty)$, decreasing in $(-\infty,0)$,  with a minimum at the point $0\}$ is a generator of the order
$\preceq_{\textup{bd}}$.

In accordance with Lemma \ref{extension}, for any $f\in\mathcal G$, the mapping $g:\mathbb R^2\rightarrow \mathbb R$ given by  $g(x,y)=f(x)$, for all $(x,y)\in\mathbb R^2$, belongs to $\mathcal{D}_{\textup{bd:j}}$. The condition $X\preceq_{\textup{bd:j}}Y$  implies that $E[g(X,Y)]\leq E[g(Y,X)]$, that is, $E[f(X)]\leq E[f(Y)]$, and so, $X\preceq_{\textup{bd}}Y$.
 \end{proof}
 
 As we will see later, the converse of the above proposition does not hold. 
 
 Observe that Definition \ref{definition} provides a reflexive relation. Notice that the definition of the joint bidirectional stochastic order includes the dependence between the variables but this affects the transitivity properties. Let us see that the joint bidirectional stochastic order is antisymmetric when equality in distribution is considered.

 \begin{corollary}
The relation $X\preceq_{\textup{bd:j}}Y$ is antisymmetric, where the equality is in distribution.
\end{corollary}

\begin{proof}
%Reflexivity and transitivity of $\preceq_{\textup{bd:j}}$ is clear. In relation to the antisymmetric property, 
Let $(X,Y)$ be a bivariate random vector such that $X\preceq_{\textup{bd:j}}Y$ and $Y\preceq_{\textup{bd:j}}X$. By Proposition \ref{bdjimpliesbd}, $X\preceq_{\textup{bd:j}}Y$ implies $X\preceq_{\textup{bd}}Y$, and $Y\preceq_{\textup{bd:j}}X$ leads to $Y\preceq_{\textup{bd}}X$. Since $\preceq_{\textup{bd}}$ is a partial order on the class of random variables, where equality is in distribution (see Proposition 4 of \cite{Lo10}), then $X\sim_{\textup{st}} Y$.
\end{proof}

The following result shows that for bivariate random vectors with independent components, the joint bidirectional stochastic order is equivalent to the bidirectional stochastic order.

 \begin{proposition}\label{bdjequivalentbd}
Let $(X,Y)$ be a bivariate random vector such that $X$ and $Y$ are independent. Then, $X\preceq_{\textup{bd:j}}Y$ if, and only if,  $X\preceq_{\textup{bd}}Y$.
 \end{proposition}

\begin{proof}
From Proposition \ref{bdjimpliesbd}, we just need to prove that $X\preceq_{\textup{bd}}Y$ implies $X\preceq_{\textup{bd:j}}Y$ when $X$ and $Y$ are independent.

Let $g\in\mathcal{D}_{\textup{bd:j}}$ such that $E[g(X,Y)]$ and $E[g(Y,X)]$ exist.

Let us first observe that, if $h:\mathbb R\rightarrow\mathbb R$ is increasing in $[0,+\infty)$ and decreasing in $(-\infty,0]$, and $x,z\in\mathbb R$ satisfy $x_+\leq z_+$ and $x_-\leq z_-$, then $h(x)\leq h(z)$. Indeed, if $x>0$, then $z_+\geq x_+=x>0$, so $z=z_+\geq x>0$ and $h(x)\leq h(z)$; if $x<0$, then $z_-\geq x_->0$, so $z=-z_-\leq x<0$ and $h(x)\leq h(z)$; finally, if $x=0$, then $h(0)\leq h(z)$, since $h$ attains its minimum at the point $0$. By the definition of $\mathcal{D}_{\textup{bd:j}}$, this applies to the mapping $x\mapsto\Delta g(x,y)$ for any $y\in\mathbb R$, and, since $-\Delta g(y,x)=\Delta g(x,y)$, it also applies to the mapping $x\mapsto-\Delta g(y,x)$ for any $y\in\mathbb R$. Hence, for any $x,y,z\in\mathbb R$ with $x_+\leq z_+$ and $x_-\leq z_-$,
\begin{equation}\label{twoineq}
\Delta g(x,y)\leq\Delta g(z,y)\quad\text{and}\quad \Delta g(y,z)\leq\Delta g(y,x).
\end{equation}

In accordance with Proposition 2 of \cite{Lo10}, the condition $X\preceq_{\textup{bd}}Y$ is equivalent to the existence of a probability space $(\Omega,\mathcal A,P)$ and a bivariate random vector $(\widetilde X,\widetilde Y)$ defined on $\Omega$ such that $X\sim_{\textup{st}}\widetilde X$, $Y\sim_{\textup{st}}\widetilde Y$, $\widetilde X_+\leq\widetilde Y_+$ and $\widetilde X_-\leq\widetilde Y_-$.

In order to obtain two independent copies of $(\widetilde X,\widetilde Y)$, consider the product probability space $(\Omega\times\Omega,\mathcal A\otimes\mathcal A,P\otimes P)$ and, for any $(\omega_1,\omega_2)\in\Omega\times\Omega$, let $\widetilde X_i(\omega_1,\omega_2)=\widetilde X(\omega_i)$ and $\widetilde Y_i(\omega_1,\omega_2)=\widetilde Y(\omega_i)$, $i=1,2$. Clearly, $(\widetilde X_i)_+\leq(\widetilde Y_i)_+$ and $(\widetilde X_i)_-\leq(\widetilde Y_i)_-$, $i=1,2$. Moreover, for any Borel sets $B_1,B_2\subset\mathbb R$, since $X$ and $Y$ are independent,
\[
\begin{array}{rcl}
(P\otimes P)(\widetilde X_1\in B_1,\widetilde Y_2\in B_2)&=&(P\otimes P)\big(\widetilde X^{-1}(B_1)\times\widetilde Y^{-1}(B_2)\big)\\
&=&P(X\in B_1)\,P(Y\in B_2)\\
&=&P(X\in B_1,Y\in B_2),
\end{array}
\]
so that $(\widetilde X_1,\widetilde Y_2)\sim_{\textup{st}}(X,Y)$. In the same way, $(\widetilde X_2,\widetilde Y_1)\sim_{\textup{st}}(X,Y)$, and $(\widetilde Y_1,\widetilde X_2)\sim_{\textup{st}}(\widetilde Y_2,\widetilde X_1)\sim_{\textup{st}}(Y,X)$.

Applying \eqref{twoineq} to the first argument and then to the second one, we obtain
\[
\Delta g(\widetilde Y_1,\widetilde X_2)\geq \Delta g(\widetilde X_1,\widetilde X_2)\geq \Delta g(\widetilde X_1,\widetilde Y_2),
\]
that is,
\[
g(\widetilde Y_1,\widetilde X_2)+g(\widetilde Y_2,\widetilde X_1)\geq g(\widetilde X_1,\widetilde Y_2)+g(\widetilde X_2,\widetilde Y_1).
\]
The two terms on each side of the above inequality have the same distribution. Taking expectations with respect to $P\otimes P$, we obtain $2E[g(Y,X)]\geq 2E[g(X,Y)]$, which implies $X\preceq_{\textup{bd:j}}Y$.
\end{proof}

\begin{corollary}
 Let $(X,Y)$ be a bivariate random vector. Then, $X\preceq_{\textup{bd}}Y$ if, and only if, for any independent random variables $\widehat X$ and $\widehat Y$ such that $\widehat X\sim_{\textup{st}} X$ and $\widehat Y\sim_{\textup{st}} Y$, it holds that $\widehat X\preceq_{\textup{bd:j}}\widehat Y$. 
\end{corollary}

\begin{proof}
Let $(X,Y)$ be a bivariate random vector with $X\preceq_{\textup{bd}}Y$. Let $\widehat X$ and $\widehat Y$ be independent random variables with $\widehat X\sim_{\textup{st}} X$ and $\widehat Y\sim_{\textup{st}} Y$. Therefore, $\widehat X\preceq_{\textup{bd}}\widehat Y$. By Proposition \ref{bdjequivalentbd}, we have that $\widehat X\preceq_{\textup{bd:j}}\widehat Y$.

Conversely,  $\widehat X\preceq_{\textup{bd:j}}\widehat Y$ implies $\widehat X\preceq_{\textup{bd}}\widehat Y$ from Proposition \ref{bdjimpliesbd} and, thus, $X\preceq_{\textup{bd}}Y$.
\end{proof}

Additional properties of the class of mappings $\mathcal{D}_{\textup{bd:j}}$ are stated in the
following lemma. They will be used in subsequent results to provide characterizations
of the joint bidirectional order.

\begin{lemma}\label{g_with_y}
Let $g\in\mathcal{D}_{\textup{bd:j}}$ and let $\Delta g(x,y)=g(x,y)-g(y,x)$. It holds that:
\begin{itemize}
\item[(i)] $\Delta g(x,y)$ is decreasing in $y\in[0,+\infty)$ for any $x\in\mathbb R$.
\item[(ii)] $\Delta g(x,y)$ is increasing in $y\in(-\infty,0]$ for any $x\in\mathbb R$.
\end{itemize}
\end{lemma}

\begin{proof}
Since $\Delta g(x,y)=-\Delta g(y,x)$, for any $(x,y)\in\mathbb R^2$, and $\Delta g(x,y)$ is increasing in $x\in[0,+\infty)$ for any $y\in\mathbb R$, $\Delta g(y,x)$ is decreasing in $x\in[0,+\infty)$ for any $y\in\mathbb R$, which proves (i) of the lemma.

Moreover, $\Delta g(x,y)$ is decreasing in $x\in(-\infty,0]$ for any $y\in\mathbb R$, thus $\Delta g(y,x)$ is increasing in $x\in(-\infty,0]$ for any $y\in\mathbb R$, that is, condition (ii) of the lemma.
\end{proof}

Some characterizations of the joint bidirectional stochastic order are developed in the following results. For such a purpose, some (non-stochastic) partial orders are introduced:

\begin{itemize}
\item[a)] Given $x,y\in\mathbb R$, let $\preceq_{\textup{1}}$ be the binary relation on $\mathbb R$ defined as
\[
x\preceq_{\textup{1}}y\;\;\text{ if }\;\;\left\{\begin{array}{ll}
x\leq y, & \text{ when }x>0,\\
y\leq x, & \text{ when }x<0,\\
y\in\mathbb R, & \text{ when }x=0.
\end{array}\right.
\]
Roughly speaking, $x\preceq_{\textup{1}}y$ holds when $y$ is more distant than $x$ from the origin. Recall that the idea of ``more distant from the origin'' is behind the bidirectional order.
\item[b)] Given $\mathbf x=(x_1,x_2),\mathbf y=(y_1,y_2)\in\mathbb R^2$, let $\preceq$ be the binary relation on $\mathbb R^2$ defined as 
\[
\mathbf x\preceq\mathbf y \;\;\text{ if }\;\;\left\{\begin{array}{l}
x_1\preceq_{\textup{1}} y_1,\\
y_2\preceq_{\textup{1}} x_2.
\end{array}\right.
\]
\end{itemize}
It can be seen that $\preceq_{\textup{1}}$ and $\preceq$ are closed partial orders on $\mathbb R$ and $\mathbb R^2$, respectively.

Let $\mathcal F^{\preceq}$ be the class of preserving mappings of the partial order $\preceq$, that is,
\[
\mathcal F^{\preceq}=\{f:\mathbb R^2\rightarrow\mathbb R\mid f(\mathbf x)\leq f(\mathbf y)\text{ when }\mathbf x\preceq \mathbf y\}.
\]
Notice that $\preceq$ is the product order of $\preceq_{\textup{1}}$ and $\preceq_{\textup{1}}^{\textup{d}}$. It is not hard to see that the upper sets of $\preceq$ are (Borel) measurable, and so the mappings in $\mathcal F^{\preceq}$ are measurable.

Let $\preceq^g$ be the stochastic order generated by the partial order $\preceq$ on $\mathbb R^2$ and the class of preserving functions $\mathcal{F}^{\preceq}$. That is, given two probabilities $P$ and $Q$ on the measurable space $(\mathbb R^2,\mathcal B_2)$, where $\mathcal B_2$ stands for the usual Borel $\sigma$-algebra on $\mathbb R^2$, $P\preceq^g Q$ when
\[
\int _{\mathbb R^2}fdP\leq \int _{\mathbb R^2}fdQ,
\]
for any $f\in \mathcal{F}^{\preceq}$ such that the expectations exist (see, for example, Section 2.6 of \cite{MuSto02} for stochastic orders generated by closed partial orders).

The following results show that the joint bidirectional stochastic order is equivalent to the above stochastic order, that is, the joint bidirectional order is equivalent to a stochastic order generated by a (non-stochastic) partial order on $\mathbb R^2$ and
the class of preserving mappings of such a partial order.

Next result shows that the above class of preserving mappings is a subset of the class $\mathcal{D}_{\textup{bd:j}}$.

\begin{lemma}\label{lemma_f_in_d}
Under the above conditions, $\mathcal{F}^{\preceq}\subset\mathcal{D}_{\textup{bd:j}}$.
\end{lemma}

\begin{proof}
Let $f\in\mathcal{F}^{\preceq}$.

Let $x\in[0,+\infty)$, $y\in\mathbb R$ and $\varepsilon>0$. It holds that $(x,y)\preceq (x+\varepsilon,y)$ and $(y,x+\varepsilon)\preceq (y,x)$. Since $f$ preserves the partial order $\preceq$, we have that $f(x,y)\leq f(x+\varepsilon,y)$ and $f(y,x+\varepsilon)\leq f(y,x)$. Thus,
\[
f(x+\varepsilon,y)-f(y,x+\varepsilon) \geq f(x,y)-f(y,x).
\]
That is, $f$ fulfills condition (i) of the class of mappings $\mathcal{D}_{\textup{bd:j}}$.

Let $x\in(-\infty,0]$, $y\in\mathbb R$ and $\varepsilon>0$. It holds that $(x,y) \preceq (x-\varepsilon,y)$ and
$(y,x-\varepsilon) \preceq (y, x)$. Since $f\in\mathcal{F}^{\preceq}$, $f(x,y) \leq f(x-\varepsilon,y)$ and
$f(y,x-\varepsilon) \leq f(y, x)$. As a consequence,
\[
f(x-\varepsilon,y)-f(y,x-\varepsilon) \geq f(x,y)-f(y,x).
\]
Thus, $f$ satisfies condition (ii) of the class $\mathcal{D}_{\textup{bd:j}}$. Therefore, $f\in\mathcal{D}_{\textup{bd:j}}$ and $\mathcal{F}^{\preceq}\subset \mathcal{D}_{\textup{bd:j}}$.
\end{proof}

\begin{theorem}
Let $(X,Y)$ be a bivariate random vector. Then, $X\preceq_{\textup{bd:j}}Y$ if, and only if, $(X,Y)\preceq^g(Y,X)$.
\end{theorem}

\begin{proof}

Assume that $X\preceq_{\textup{bd:j}}Y$, then $(X,Y)\preceq^g(Y,X)$ follows from Lemma \ref{lemma_f_in_d}.

Conversely, suppose that $(X,Y)\preceq^g(Y,X)$.

By \cite{Kamaeetal77} and \cite{KaKren78} (see also
Section 2.6 of the book \cite{MuSto02}), the condition $(X,Y)\preceq^g(Y,X)$ is equivalent to the existence of a probability space, say $(\Omega,\mathcal A,P)$ and random vectors $W=(W_1,W_2),Z=(Z_1,Z_2):\Omega\rightarrow \mathbb R^2$ such that $W\sim_{\textup{st}} (X,Y)$, $Z\sim_{\textup{st}} (Y,X)$ and $W\preceq Z$ \textit{a.s.} $[P]$. Thus, it holds that $W_1\preceq_{\textup{1}}Z_1$ and $Z_2\preceq_{\textup{1}}W_2$ \textit{a.s}. $[P]$.

Given $g\in\mathcal{D}_{\textup{bd:j}}$, it holds that
\begin{multline*}
\Delta g(Z_1,Z_2)=g(Z_1,Z_2)-g(Z_2,Z_1)\geq g(W_1,Z_2)-g(Z_2,W_1)\\ \geq g(W_1,W_2)-g(W_2,W_1)=\Delta g(W_1,W_2)\; \textit{a.s.} \; [P],
\end{multline*}
where the first inequality follows from the condition $W_1\preceq_{\textup{1}}Z_1$ \textit{a.s.} $[P]$ and the properties of the mappings of the class $\mathcal{D}_{\textup{bd:j}}$, and the second inequality
is because the relation $Z_2\preceq_{\textup{1}}W_2$ \textit{a.s.} $[P]$ and Lemma \ref{g_with_y}.

As a consequence,
\[
E[g(Z_1,Z_2)]-E[g(Z_2,Z_1)]\geq E[g(W_1,W_2)]-E[g(W_2,W_1)],
\] 
that is,
\[
E[g(Z_1,Z_2)]+E[g(W_2,W_1)]\geq E[g(Z_2,Z_1)]+E[g(W_1,W_2)],
\] 
equivalently,
\[
2E[g(Z_1,Z_2)]\geq 2E[g(Z_2,Z_1)],
\] 
that is, $E[g(Y,X)]\geq E[g(X,Y)]$, which proves $X\preceq_{\textup{bd:j}}Y$.
\end{proof}

Other characterizations of the joint bidirectional stochastic order can be deduced as a consequence of the above result.

\begin{proposition}\label{characterizations}
Let $(X,Y)$ be a bivariate random vector. The following
conditions are equivalent:
\begin{itemize}
\item[(i)] $X\preceq_{\textup{bd:j}}Y$.
\item[(ii)] there exists a probability space $(\Omega,\mathcal A,P)$ and bivariate random vectors $W,Z:\Omega\rightarrow \mathbb R^2$ with $W\sim_{\textup{st}} (X,Y)$, $Z\sim_{\textup{st}} (Y,X)$ such that $W\preceq Z$ \textit{a.s.} $[P]$.
\item[(iii)] $\int_{\mathbb R^2}fdP_{(X,Y)}\leq \int_{\mathbb R^2}fdP_{(Y,X)}$ for any bounded and continuous mapping $f\in\mathcal F^\preceq$.
\item[(iv)] $P_{(X,Y)}(U)\leq P_{(Y,X)}(U)$ for any upper set (with respect to the partial order $\preceq$ on $\mathbb R^2$) $U\subset \mathbb R^2$.
\item[(v)] $P_{(X,Y)}(U)\leq P_{(Y,X)}(U)$ for any closed upper set (with respect to the partial order $\preceq$ on $\mathbb R^2$) $U\subset \mathbb R^2$.
\end{itemize}
\end{proposition}

\begin{proof}
The result follows from \cite{Kamaeetal77}, or for instance, by Theorem 2.6.4 in \cite{MuSto02}.
\end{proof}

\begin{corollary}\label{coracs}
Let $(X,Y)$ be a bivariate random vector. If $X\preceq_{\textup{1}} Y$ \textit{a.s.} $[P]$, then $X\preceq_{\textup{bd:j}}Y$.
\end{corollary}

\begin{proof}
It follows from ii) in Proposition \ref{characterizations}.
\end{proof}

The following result shows that $\preceq_{\textup{bd:j}}$ is closed under weak convergence.

\begin{proposition}
Let $(X_n,Y_n)$ and $(X,Y)$ be bivariate random vectors with $n\in\mathbb N$. If $X_n\preceq_{\textup{bd:j}}Y_n$ for $n\in\mathbb N$, and $\lim_{n\to\infty} (X_n,Y_n)=(X,Y)$ weakly, then $X\preceq_{\textup{bd:j}}Y$. 
\end{proposition}

\begin{proof}
It is a consequence of (iii) in Proposition \ref{characterizations}.
\end{proof}

The following lemma provides conditions on a mapping $\phi:\mathbb R\rightarrow\mathbb R$
under which it preserves the partial order $\preceq_{\textup{1}}$ on $\mathbb R$.

\begin{lemma}\label{1preserving}
Let $\phi:\mathbb R\rightarrow\mathbb R$ be a mapping such that it is increasing in
$[0,+\infty)$, decreasing in $(-\infty,0]$ and $\phi(0)\geq 0$. Then, $x\preceq_{\textup{1}} y$
implies $\phi(x)\preceq_{\textup{1}}\phi(y)$, for any $x,y\in\mathbb R$.
\end{lemma}

\begin{proof}
The conditions on $\phi$ imply that it attains its minimum at the point $0$, and so
$\phi\geq\phi(0)\geq 0$. Therefore, $\phi(x)_+=\phi(x)$ and $\phi(x)_-=0$ for any
$x\in\mathbb R$, and thus $\phi(x)\preceq_{\textup{1}}\phi(y)$ is equivalent to
$\phi(x)\leq\phi(y)$. Now, if $x\preceq_{\textup{1}} y$, then either $0< x\leq y$, or
$y\leq x< 0$, or $x=0$, and in the three cases the conditions on $\phi$ give
$\phi(x)\leq\phi(y)$.
\end{proof}

\begin{proposition}
Let $(X,Y)$ be a bivariate random vector. Let $\phi:\mathbb R\rightarrow\mathbb R$
be a mapping such that it is increasing in $[0,+\infty)$, decreasing in $(-\infty,0]$
and $\phi(0)\geq 0$. If $X\preceq_{\textup{bd:j}}Y$, then
$\phi(X)\preceq_{\textup{bd:j}}\phi(Y)$.
\end{proposition}

\begin{proof}
In accordance with ii) in Proposition \ref{characterizations}, there exists a probability space $(\Omega,\mathcal A,P)$ and $(W_1,W_2),(Z_1,Z_2):\Omega\rightarrow \mathbb R^2$ bivariate random vectors with $(W_1,W_2)\sim_{\textup{st}}(X,Y)$ and $(Z_1,Z_2)\sim_{\textup{st}}(Y,X)$, such that $(W_1,W_2)\preceq (Z_1,Z_2)$ \textit{a.s.} $[P]$.

By Lemma \ref{1preserving}, $(\phi(W_1),\phi(W_2))\preceq (\phi(Z_1),\phi(Z_2))$ \textit{a.s.} $[P]$. Trivially, $(\phi(W_1),\phi(W_2))\sim_{\textup{st}}(\phi(X),\phi(Y))$ and $(\phi(Z_1),\phi(Z_2))\sim_{\textup{st}}(\phi(Y),\phi(X))$, and so $\phi(X)\preceq_{\textup{bd:j}}\phi(Y)$.
\end{proof}

The following result shows that the joint bidirectional stochastic order and the joint usual stochastic order are equivalent when random variables take on positive values.

\begin{proposition}\label{stj_equivalent_bdj}
Let $(X,Y)$ be a bivariate random vector with $(X,Y)\in[0,+\infty)^2$ \textit{a.s.} Then, $X\preceq_{\textup{st:j}}Y$ if, and only if, $X\preceq_{\textup{bd:j}}Y$.
\end{proposition}

\begin{proof}
Given a mapping $f:\mathbb R^2\rightarrow \mathbb R$, let $f_{++}:\mathbb R^2\rightarrow \mathbb R$ with $f_{++}(x,y)=f(x_+,y_+)$ for all $(x,y)\in\mathbb R^2$.

Assume that $X\preceq_{\textup{st:j}}Y$ and let $g\in\mathcal D_{\textup{bd:j}}$. It holds that
\[
g_{++}(x,y)-g_{++}(y,x)=\left\{\begin{array}{ll}
g(x,y)-g(y,x) & \text{when } x\geq 0, y\geq 0,\\
g(0,y)-g(y,0) & \text{when } x< 0, y\geq 0,\\
g(x,0)-g(0,x) & \text{when } x\geq 0, y< 0,\\
g(0,0)-g(0,0) & \text{when } x< 0, y< 0,\\
\end{array}\right.
\]
for any $(x,y)\in\mathbb R^2$. It is not hard to see that $g_{++}\in\mathcal D_{\textup{st:j}}$. As a consequence,
\[
E[g_{++}(X,Y)]=E[g(X_+,Y_+)]=E[g(X,Y)]\leq E[g_{++}(Y,X)]=E[g(Y,X)],
\]
which proves $X\preceq_{\textup{bd:j}}Y$.

Conversely, suppose that $X\preceq_{\textup{bd:j}}Y$ and let $g\in\mathcal D_{\textup{st:j}}$. It can be seen that $g_{++}\in\mathcal D_{\textup{bd:j}}$. Therefore,
\[
E[g_{++}(X,Y)]=E[g(X,Y)]\leq E[g_{++}(Y,X)]=E[g(Y,X)],
\]
and so $X\preceq_{\textup{st:j}}Y$.
\end{proof}

The above result allows us to prove that the joint bidirectional stochastic order is strictly stronger than the bidirectional stochastic order.

Notice that for random variables $X$ and $Y$ satisfying that $X,Y\in[0,+\infty)$ \textit{a.s.}, it holds that $X\preceq_{\textup{bd}}Y$ if, and only if,  $X\preceq_{\textup{st}}Y$ (see Proposition 11
in \cite{Lo10}). Thus, for a bivariate random vector $(X,Y)$ with $(X,Y)\in[0,+\infty)^2$, $X\preceq_{\textup{bd:j}}Y$ is equivalent to $X\preceq_{\textup{st:j}}Y$, and $X\preceq_{\textup{bd}}Y$ is the same as  $X\preceq_{\textup{st}}Y$.

Example 2.1 in \cite{PeZa15} contains an instance of a
bivariate random vector $(X,Y)\in[0,+\infty)^2$  such that $X\preceq_{\textup{st:j}}Y$ is false but $X\preceq_{\textup{st}}Y$ holds, and thus, $X\preceq_{\textup{bd:j}}Y$ is false but $X\preceq_{\textup{bd}}Y$ holds. The following example provides an explicit instance of such a situation.

\begin{example}\label{strictexample}
Let $X$ be a random variable with uniform distribution on $\{0,1,2\}$ and let
$Y=(X+1)\!\bmod 3$. Since $Y$ has the same distribution as $X$, it holds that
$X\sim_{\textup{st}}Y$, and so $X\preceq_{\textup{bd}}Y$.

Nevertheless, let $g:\mathbb R^2\rightarrow\mathbb R$ with
$g(x,y)=I_{(3/2,+\infty)}(|x|-|y|)$ for any $(x,y)\in\mathbb R^2$. Notice that
$\Delta g(x,y)=I_{(3/2,+\infty)}(|x|-|y|)-I_{(3/2,+\infty)}(|y|-|x|)$ is increasing in $|x|$
for any $y\in\mathbb R$, and so $g\in\mathcal D_{\textup{bd:j}}$.
The bivariate random vector $(X,Y)$ takes on the values $(0,1)$, $(1,2)$ and $(2,0)$,
each of them with probability $1/3$, and therefore
\begin{multline*}
E[g(X,Y)]=P\big(|X|>|Y|+3/2\big)=1/3>\\0=P\big(|Y|>|X|+3/2\big)=E[g(Y,X)],
\end{multline*}
which shows that $X\preceq_{\textup{bd:j}}Y$ does not hold. Therefore, the joint bidirectional stochastic order is strictly stronger than the bidirectional stochastic order. Moreover, since $X,Y\geq 0$, Proposition \ref{stj_equivalent_bdj} shows that $X\preceq_{st:j}Y$ does not hold either, while $X\preceq_{st}Y$ is satisfied. Observe that the mapping $g$ considered above compares the absolute values of both
variables jointly, through probabilities of the form $P(|X|>|Y|+c)$ and
$P(|Y|>|X|+c)$. As will be seen in Corollary~\ref{dailyinterpretation}, comparisons
of this type play a key role in the interpretation of the joint bidirectional
stochastic order.
\end{example}

\begin{proposition}\label{bdj_bdjwithminus}
Let $(X,Y)$ be a bivariate random vector. Then, $X\preceq_{\textup{bd:j}}Y$ if, and only if, $-X\preceq_{\textup{bd:j}}-Y$.
\end{proposition}

\begin{proof}
Given a mapping $f:\mathbb R^2\rightarrow \mathbb R$, let $f^{--}:\mathbb R^2\rightarrow \mathbb R$ be defined as $f^{--}(x,y)=f(-x,-y)$ for any $(x,y)\in\mathbb R^2$.

Let $g\in\mathcal D_{\textup{bd:j}}$ and consider the mapping $g^{--}$. Let $x\in[0,+\infty)$, $y\in\mathbb R$ and $\varepsilon>0$. We have that
\begin{multline*}
g^{--}(x+\varepsilon,y)-g^{--}(y,x+\varepsilon)-[g^{--}(x,y)-g^{--}(y,x)]\\
=g(-x-\varepsilon,-y)-g(-y,-x-\varepsilon)-[g(-x,-y)-g(-y,-x)]\geq 0,
\end{multline*}
because of condition (ii) of the class of mappings $\mathcal D_{\textup{bd:j}}$. Therefore, $g^{--}$ satisfies condition (i) of $\mathcal D_{\textup{bd:j}}$.

Now, let $x\in(-\infty,0]$, $y \in \mathbb R$ and $\varepsilon > 0$ such that $x+\varepsilon\leq 0$. It holds that
\begin{multline*}
g^{--}(x+\varepsilon,y)-g^{--}(y,x+\varepsilon)-[g^{--}(x,y)-g^{--}(y,x)]\\
=g(-x-\varepsilon,-y)-g(-y,-x-\varepsilon)-[g(-x,-y)-g(-y,-x)]\leq 0,
\end{multline*}
because of condition (i) of the class of mappings $\mathcal D_{\textup{bd:j}}$. Therefore, $g^{--}$ satisfies condition (ii) of $\mathcal D_{\textup{bd:j}}$.

Therefore, $g^{--}\in\mathcal D_{\textup{bd:j}}$ when $g\in\mathcal D_{\textup{bd:j}}$.

Suppose that $X\preceq_{\textup{bd:j}}Y$. Given any $g\in\mathcal D_{\textup{bd:j}}$, since $g^{--}\in\mathcal D_{\textup{bd:j}}$, we have that
\[
E[g^{--}(X,Y)]=E[g(-X,-Y)]\leq E[g^{--}(Y,X)]=E[g(-Y,-X)],
\]
and so, $-X\preceq_{\textup{bd:j}}-Y$.

The converse is a consequence of the proven part.
\end{proof}

The following results reinforce the underlying idea of concentration of probability around the origin of the joint bidirectional stochastic order.

\begin{proposition}
Let $(X,Y)$ be a bivariate random vector such that $X\preceq_{\textup{bd:j}}Y$. Then, $|X|\preceq_{\textup{st:j}}|Y|$.
\end{proposition}

\begin{proof}
Let $g\in \mathcal D_{\textup{st:j}}$. It is not hard to prove that the mapping $g_{|\bullet|}:\mathbb R^2\rightarrow \mathbb R$ defined as $g_{|\bullet|}(x,y)=g(|x|,|y|)$ for any $(x,y)\in\mathbb R^2$, belongs to the class $\mathcal D_{\textup{bd:j}}$.

As a consequence, we have that $E[g_{|\bullet|}(X,Y)]\leq E[g_{|\bullet|}(Y,X)]$ for any $g\in \mathcal D_{\textup{st:j}}$, that is, $E[g(|X|,|Y|)]\leq E[g(|Y|,|X|)]$, and so, $|X|\preceq_{\textup{st:j}}|Y|$.
\end{proof}

\begin{proposition}
Let $(X,Y)$ be a bivariate random vector such that $X\preceq_{\textup{bd:j}}Y$. Then, $X_+\preceq_{\textup{st:j}}Y_+$ and $X_-\preceq_{\textup{st:j}}Y_-$.
\end{proposition}

\begin{proof}
In accordance with the proof of Proposition \ref{stj_equivalent_bdj}, for any $g\in\mathcal D_{\textup{st:j}}$,
the mapping $g_{++}:\mathbb R^2\rightarrow \mathbb R$, with $g_{++}(x,y)=g(x_+,y_+)$ for any $(x,y)\in\mathbb R^2$, belongs to $\mathcal D_{\textup{bd:j}}$.

Let $g\in\mathcal D_{\textup{st:j}}$. Since $X\preceq_{\textup{bd:j}}Y$, $E[g_{++}(X,Y)]\leq E[g_{++}(Y,X)]$, which is the same as $E[g(X_+,Y_+)]\leq E[g(Y_+,X_+)]$, that is, $X_+\preceq_{\textup{st:j}}Y_+$.

On the other hand, by Proposition \ref{bdj_bdjwithminus}, $X\preceq_{\textup{bd:j}}Y$ implies $-X\preceq_{\textup{bd:j}}-Y$. Applying the proven part, we obtain that $(-X)_+\preceq_{\textup{st:j}}(-Y)_+$, that is, $X_-\preceq_{\textup{st:j}}Y_-$.
\end{proof}

\begin{proposition}
Let $(X,Y)$ be a bivariate random vector such that $X\preceq_{\textup{bd:j}}Y$. Then, $|X|-|Y|\preceq_{\textup{st:j}}|Y|-|X|$.
\end{proposition}

\begin{proof}
Let $g\in\mathcal D_{\textup{st:j}}$. Define the mapping $h:\mathbb R^2\rightarrow \mathbb R$ given by $h(x,y)=g(|x|-|y|,|y|-|x|)$ for any $(x,y)\in\mathbb R^2$. If we prove that $h\in\mathcal D_{\textup{bd:j}}$, then $E[h(X,Y)]\leq E[h(Y,X)]$, that is, 
\[
E[g(|X|-|Y|,|Y|-|X|)]\leq E[g(|Y|-|X|,|X|-|Y|)],
\]
which would lead to the result.

Notice that, for any $(x,y)\in\mathbb R^2$, 
\[
h(x,y)-h(y,x)=g(|x|-|y|,|y|-|x|)-g(|y|-|x|,|x|-|y|).
\]

%Since $g\in\mathcal D_{\textup{st:j}}$, $g(z_1,z_2)-g(z_2,z_1)$ increases in $z_1$, for any $z_2\in\mathbb R$, and decreases in $z_2$, %for any $z_1\in\mathbb R$ (see page 652 in \cite{ShaYao91}, for the decreasing condition).

Assume that $x\in[0,+\infty)$. When $x$ increases, so does $|x|-|y|$, and $|y|-|x|$ decreases. Thus, $g(|x|-|y|,|y|-|x|)-g(|y|-|x|,|x|-|y|)$ increases for any $y\in\mathbb R$. That is, $h$ satisfies condition (i) of the class of mappings $\mathcal D_{\textup{bd:j}}$.

Now, take $x\in(-\infty,0]$. When $x$ decreases, so does $|y|-|x|$, and $|x|-|y|$ increases. Hence, $g(|x|-|y|,|y|-|x|)-g(|y|-|x|,|x|-|y|)$ increases for any $y\in\mathbb R$. Therefore, $h$ satisfies condition (ii) of the class of mappings $\mathcal D_{\textup{bd:j}}$.

As a consequence, $h\in\mathcal D_{\textup{bd:j}}$, which proves the result.
\end{proof}

The following corollary provides an interpretation of the joint bidirectional order in terms of
the pairwise behaviour of $X$ and $Y$: it is more likely that $Y$ exceeds $X$ in absolute
value by any given amount than the other way round.

\begin{corollary}\label{dailyinterpretation}
Let $(X,Y)$ be a bivariate random vector such that $X\preceq_{\textup{bd:j}}Y$. Then,
\[
P\big(|X|>|Y|+c\big)\leq P\big(|Y|>|X|+c\big),\quad\text{for any } c\geq 0 .
\]
\end{corollary}

\begin{proof}
Given $c\geq 0$, let $g:\mathbb R^2\rightarrow\mathbb R$ with $g(u,v)=I_{(c,+\infty)}(u)$
for any $(u,v)\in\mathbb R^2$. Notice that $\Delta g(u,v)=I_{(c,+\infty)}(u)-I_{(c,+\infty)}(v)$
is increasing in $u\in\mathbb R$ for any $v\in\mathbb R$, that is,
$g\in\mathcal{D}_{\textup{st:j}}$. By the above proposition,
$|X|-|Y|\preceq_{\textup{st:j}}|Y|-|X|$, and therefore
\[
E[g(|X|-|Y|,|Y|-|X|)]\leq E[g(|Y|-|X|,|X|-|Y|)],
\]
which is the stated inequality.
\end{proof}

Notice that such a comparison is not
available from the bidirectional order $\preceq_{\textup{bd}}$, which only involves the
marginal distributions of $X$ and $Y$.

The following results show how copulas provide interesting properties.

\begin{proposition}\label{copulavar}
Let $Z$ be a random variable. Then the Fr\'echet lower bound
$W(u,v)=\max\{u+v-1,0\}$, $(u,v)\in[0,1]^2$, is a copula of the
bivariate random vector $(Z_-,Z_+)$.
\end{proposition}

\begin{proof}
It is easy to see that
$F_{Z_+}(x)=F_Z(x)\,I_{[0,+\infty)}(x)$ and
$F_{Z_-}(x)=\big(1-F_Z((-x)^-)\big)I_{[0,+\infty)}(x)$, for any $x\in\mathbb R$.
We have to prove that
$F_{(Z_-,Z_+)}(x,y)=W(F_{Z_-}(x),F_{Z_+}(y))$ for any $(x,y)\in\mathbb R^2$.

If $x<0$ or $y<0$, then $F_{(Z_-,Z_+)}(x,y)=0$ and, moreover,
$F_{Z_-}(x)=0$ or $F_{Z_+}(y)=0$, so that
$W(F_{Z_-}(x),F_{Z_+}(y))=0$.

If $x\geq 0$ and $y\geq 0$, then
\[
\begin{array}{rcl}
F_{(Z_-,Z_+)}(x,y)&=&P(-Z\leq x,\,Z\leq y)=P(-x\leq Z\leq y)\\
&=&F_Z(y)-F_Z((-x)^-)=F_{Z_+}(y)+F_{Z_-}(x)-1 .
\end{array}
\]
Since $-x\leq y$, this quantity is nonnegative, and therefore it
coincides with $W(F_{Z_-}(x),F_{Z_+}(y))$.
\end{proof}

\begin{proposition}\label{var+-}
Let $(X,Y)$ be a bivariate random vector such that $X\preceq_{\textup{bd:j}}Y$. Then, $(X_-,X_+) \preceq_{\textup{st}} (Y_-,Y_+)$, where $\preceq_{\textup{st}}$ stands for the bivariate usual stochastic order .
\end{proposition}

\begin{proof} Observe that Proposition \ref{bdjimpliesbd} ensures that $X\preceq_{\textup{bd}}Y$. By the definition of the bidirectional stochastic order, we have that $X_+\preceq_{\textup{st}}Y_+$ and $X_-\preceq_{\textup{st}}Y_-$ hold simultaneously. According to Proposition \ref{copulavar}, $W$ is a common copula of random vectors $(X_-,X_+)$ and $(Y_-,Y_+)$. Now, Theorem 3.3.8 in \cite{MuSto02} ensures the result.
\end{proof}

The following result provides conditions on the copula of a bivariate random vector, which imply the joint bidirectional stochastic order whenever the bidirectional order is satisfied.

\begin{theorem}\label{symmetriccopula}
Let $(X,Y)$ be a bivariate random vector such that $X$ and $Y$ have continuous distribution functions at the point 0. Let $C$ be a copula of $(X,Y)$. If $C$ is symmetric, then  $X\preceq_{\textup{bd}}Y$ implies $X\preceq_{\textup{bd:j}}Y$.
\end{theorem}

\begin{proof}
Recall that $X\preceq_{\textup{bd}}Y$ is equivalent to $F_X-F_Y$ pivots on 0, that is, $F_X(x)\leq F_Y(x)$ for all $x < 0$, and $F_X(x)\geq F_Y(x)$ for all $x \geq  0$. Besides, the continuity of the distribution functions of $X$ and $Y$ at 0 implies that
$F_X(0)=F_Y(0)$.

As a consequence, if $u\in(0,1)$ satisfies that $u < F_X(0)$, then $F_Y^{-1}(u)\leq F_X^{-1}(u)$, and  $F_X^{-1}(u)\leq F_Y^{-1}(u)$ when $u > F_X(0)$.

Let $\mathbf U = (U_1,U_2)$ be a random vector whose distribution function is the copula $C$, where $U_1$ and $U_2$ follow a uniform distribution on the interval $(0,1)$. It is known that $(X,Y)\sim_{\textup{st}} (F^{-1}_X (U_1),F^{-1}_Y (U_2))$. Furthermore, since $C$ is symmetric, $C$ is also a copula of $(Y,X)$ and $(Y,X)\sim_{\textup{st}} (F^{-1}_Y (U_1),F^{-1}_X (U_2))$.

By (ii) in Proposition \ref{characterizations}, the result will be proved if we see that 
\[
(F^{-1}_X (U_1),F^{-1}_Y (U_2))\preceq (F^{-1}_Y (U_1),F^{-1}_X (U_2))\; \textit{a.s.}\; [P],
\]
where $(\Omega,\mathcal A,P)$ stands for the probability space where the random vector $\mathbf U$ is defined. Notice that this is the same as $F^{-1}_X (U_1)\preceq_{\textup{1}}F^{-1}_Y (U_1)$ \textit{a.s.} $[P]$ and $F^{-1}_X (U_2)\preceq_{\textup{1}}F^{-1}_Y (U_2)$ \textit{a.s}. $[P]$.

Let us see that $F^{-1}_X (U_1)\preceq_{\textup{1}}F^{-1}_Y (U_1)$ \textit{a.s.} $[P]$. Recall that $U_1$ follows a
uniform distribution on the interval $(0,1)$, and so, $P(U_1=F_X(0))=0$.

Let $\omega\in\Omega$. If $U_1(\omega)<F_X(0)$, then $F^{-1}_Y(U_1(\omega))\leq F^{-1}_X(U_1(\omega))<0$, and $F^{-1}_X(U_1(\omega))\preceq_{\textup{1}} F^{-1}_Y(U_1(\omega))$. On the other hand, if $U_1(\omega)>F_X(0)$, then $F^{-1}_Y(U_1(\omega))\geq F^{-1}_X(U_1(\omega))>0$, which implies $F^{-1}_X(U_1(\omega))\preceq_{\textup{1}} F^{-1}_Y(U_1(\omega))$. Therefore, $F^{-1}_X(U_1)\preceq_{\textup{1}} F^{-1}_Y(U_1)$ \textit{a.s.} $[P]$.

The case $F^{-1}_X (U_2)\preceq_{\textup{1}}F^{-1}_Y (U_2)$ \textit{a.s.} $[P]$ is analogous. Hence, $$(F^{-1}_X (U_1),F^{-1}_Y (U_2))\preceq (F^{-1}_Y (U_1),F^{-1}_X (U_2)) \textit{a.s.} [P]$$ and so, $X\preceq_{\textup{bd:j}}Y$.
\end{proof}

\begin{corollary}
Let $(X,Y)$ be a bivariate random vector with the same copula as $(Y,X)$ such that $X$ and $Y$ have continuous distribution functions at the point 0. The condition  $X\preceq_{\textup{bd}}Y$ implies  $X\preceq_{\textup{bd:j}}Y$.
\end{corollary}

\begin{corollary}\label{normal}
Let $(X,Y)$ be a normal bivariate random vector with mean vector $\mu=(\mu_X,\mu_Y)$ and covariance matrix
\[
\left(\begin{array}{cc}
\sigma^2_X & \sigma_{XY}\\
\sigma_{XY} & \sigma^2_{Y}
\end{array}\right).
\]
Then,  $X-\mu_X\preceq_{\textup{bd:j}}Y-\mu_Y$ if, and only if, $\sigma_X\leq\sigma_Y$.
\end{corollary}

\begin{proof}
 Since $(X-\mu_X,Y-\mu_Y)$ has a multivariate normal distribution and normal copulas are symmetric, Theorem \ref{symmetriccopula} ensures that $X-\mu_X\preceq_{\textup{bd:j}}Y-\mu_Y$ if, and only if, $X-\mu_X\preceq_{\textup{bd}}Y-\mu_Y$.

Assume that $\sigma_X\leq\sigma_Y$. By Proposition 19 in \cite{Lo10}, we obtain that $X-\mu_X\preceq_{\textup{bd}}Y-\mu_Y$. Then, $X-\mu_X\preceq_{\textup{bd:j}}Y-\mu_Y$.

Conversely, suppose that $X-\mu_X\preceq_{\textup{bd:j}}Y-\mu_Y$ and, equivalently, $X-\mu_X\preceq_{\textup{bd}}Y-\mu_Y$. Observe that $X-\mu_X$ and $Y-\mu_Y$ have a symmetric distribution with respect to the point 0. By Proposition 16 in \cite{Lo10}, $X-\mu_X\preceq_{\textup{bd}}Y-\mu_Y$ is equivalent to $|X-\mu_X|\preceq_{\textup{st}}|Y-\mu_Y|$.

Notice that $F_{|X-\mu_X|}(a)=F_{|Z|}(a/\sigma_X)$ for all $a \geq 0$, where $Z$ stands for a $N(0,1)$ random variable which is symmetric with respect to 0. This is analogous for $Y$. Hence, $F_{|Z|}(a/\sigma_X)\geq F_{|Z|}(a/\sigma_Y)$, for all $a\geq 0$. Then, $2F_Z(a/\sigma_X)-1\geq 2F_Z(a/\sigma_Y)-1$, for all $a\geq 0$, and $\sigma_X\leq \sigma_Y$.
\end{proof}

\section{An application to benchmark-relative risk}
 
One of the most natural applications of the joint bidirectional stochastic order is the comparison of investment strategies relative to a reference benchmark. Many investors evaluate their portfolios against a market index, so that any alternative strategy carries a benchmark-relative risk, commonly summarized by the tracking error, that is, the variability of the differences between the returns of the strategy and those of the benchmark. Rather than a single summary measure, we compare the whole distributions of these differences: a distribution more concentrated around zero corresponds to a strategy whose performance stays closer to that of the benchmark.
 
To illustrate the proposed methodology, we consider two exchange-traded funds (ETFs) that offer alternative exposures to the constituents of the S\&P~500: the Invesco S\&P~500 Equal Weight ETF (RSP), which tracks the S\&P~500 Equal Weight Index, and the Invesco S\&P~500 Low Volatility ETF (SPLV), which tracks the S\&P~500 Low Volatility Index, made up of the 100 constituents with the lowest realized volatility over the previous year, weighted by the inverse of their volatility. Neither fund aims at replicating the capitalization-weighted S\&P~500; both deliberately depart from it. The question we address is which of the two strategies remains closer to the market index. Daily adjusted closing prices of both ETFs and daily values of the S\&P~500 Total Return index were obtained from Yahoo Finance for the period from January~2, 2020 to December~31, 2024, yielding $n=1257$ daily returns.
 
Let $P_t^{\mathrm{RSP}}$ and $P_t^{\mathrm{SPLV}}$ denote the adjusted closing prices of RSP and SPLV, respectively, and let $P_t^{\mathrm{S\&P}}$ denote the value of the S\&P~500 Total Return index, on trading day $t$. The corresponding daily logarithmic returns are
\[
r_t^{\mathrm{RSP}}
=\log\!\left(\frac{P_t^{\mathrm{RSP}}}{P_{t-1}^{\mathrm{RSP}}}\right),\qquad
r_t^{\mathrm{SPLV}}
=\log\!\left(\frac{P_t^{\mathrm{SPLV}}}{P_{t-1}^{\mathrm{SPLV}}}\right),\qquad
r_t^{\mathrm{S\&P}}
=\log\!\left(\frac{P_t^{\mathrm{S\&P}}}{P_{t-1}^{\mathrm{S\&P}}}\right).
\]
These returns are regarded as realizations of the random variables
$R^{\mathrm{RSP}}$, $R^{\mathrm{SPLV}}$ and $R^{\mathrm{S\&P}}$, respectively. The active returns with respect to the benchmark are defined by
\[
E^{\mathrm{RSP}}=R^{\mathrm{RSP}}-R^{\mathrm{S\&P}},
\qquad
E^{\mathrm{SPLV}}=R^{\mathrm{SPLV}}-R^{\mathrm{S\&P}},
\]
and are observed through
\[
e_t^{\mathrm{RSP}}=r_t^{\mathrm{RSP}}-r_t^{\mathrm{S\&P}},
\qquad
e_t^{\mathrm{SPLV}}=r_t^{\mathrm{SPLV}}-r_t^{\mathrm{S\&P}}.
\]
 
\begin{figure}[ht]
\centering
\includegraphics[width=0.6\textwidth]{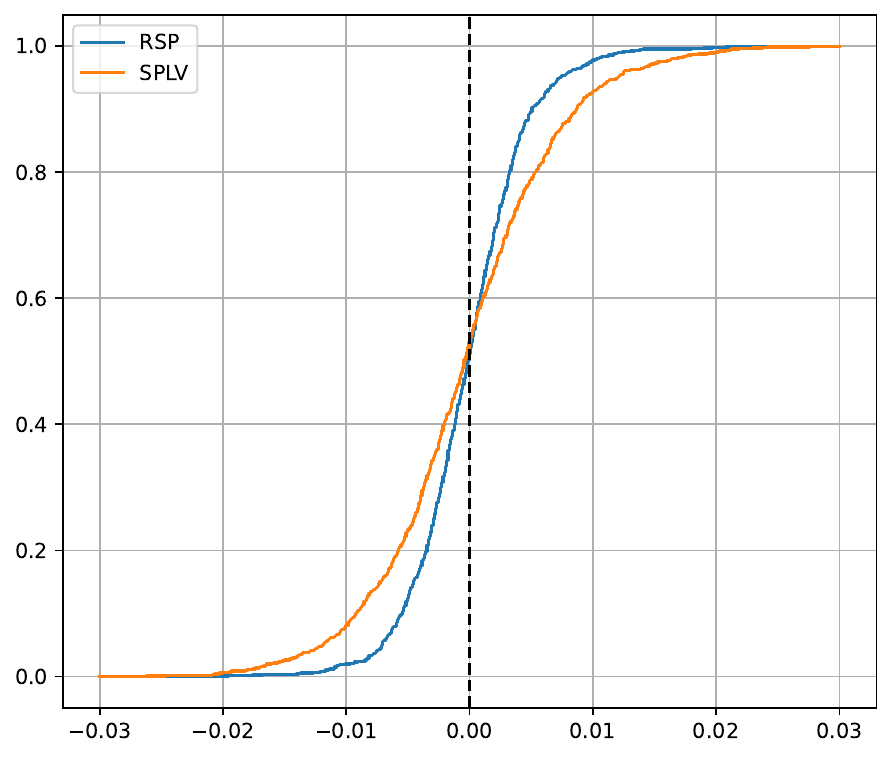}
\caption{Empirical distribution functions of the active returns of RSP and SPLV.}
\label{fig:densities}
\end{figure}

According to L\'opez-D\'iaz (2010), the bidirectional stochastic order is characterized by the pivoting of the distribution functions at the origin. The empirical distribution functions displayed in Figure~\ref{fig:densities} exhibit this characteristic behaviour, suggesting that
\[
E^{\mathrm{RSP}}\preceq_{\textup{bd}}E^{\mathrm{SPLV}}.
\]
Since the active returns measure the deviations from the market index, this preliminary comparison indicates that the returns of RSP stay closer to those of the S\&P~500 than the returns of SPLV. This is in line with the construction of both funds: RSP holds all the constituents of the index, whereas SPLV concentrates on 100 of them, typically belonging to defensive sectors. However, this conclusion is based solely on the marginal distributions of the active returns.
 
\begin{figure}[ht]
\centering
\includegraphics[width=0.6\textwidth]{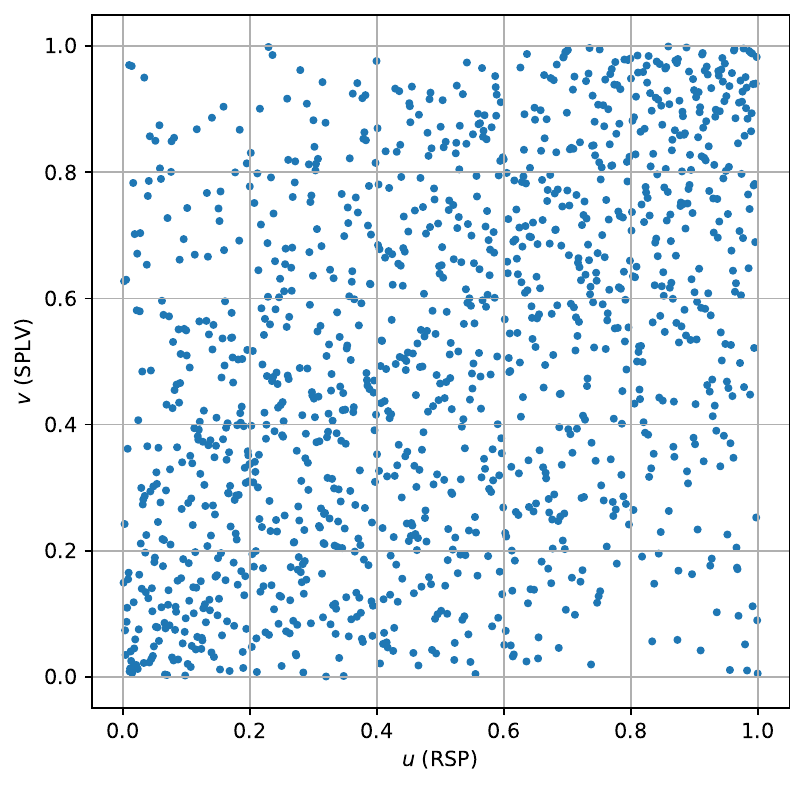}
\caption{Pseudo-observations associated with the active returns of RSP and SPLV.}
\label{fig:pseudo}
\end{figure}

Since both ETFs invest in constituents of the S\&P~500 and their active returns are computed with respect to the same index, these active returns are naturally dependent. The joint bidirectional stochastic order incorporates this dependence into the comparison. Figure~\ref{fig:pseudo} displays the pseudo-observations $(u_t,v_t)$, $t=1,\dots,n$, where $u_t$ and $v_t$ denote the ranks of $e_t^{\mathrm{RSP}}$ and $e_t^{\mathrm{SPLV}}$ within their respective samples divided by $n+1$. They reveal a moderate but clear positive dependence between both variables, the sample Kendall's tau being $\hat\tau=0.291$, with 95\% block bootstrap confidence interval $[0.241, 0.340]$.
 
As we have previously pointed out, the empirical distribution functions in Figure~\ref{fig:densities} suggest that
$E^{\mathrm{RSP}}\preceq_{\textup{bd}}E^{\mathrm{SPLV}}$. Now, recall that Proposition \ref{bdjimpliesbd} ensures that the joint bidirectional stochastic order implies the univariate bidirectional order. Then, $E^{\mathrm{RSP}}\preceq_{\textup{bd}}E^{\mathrm{SPLV}}$ is a necessary condition for $E^{\mathrm{RSP}}\preceq_{\textup{bd:j}}E^{\mathrm{SPLV}}$. Let us check the univariate bidirectional stochastic order.

We first consider the null hypothesis
\[
H_0:\; E^{\mathrm{RSP}}\preceq_{\textup{bd}}E^{\mathrm{SPLV}},
\]
using the nonparametric test proposed by L\'opez-D\'iaz (2011). The observed value of the test statistic is $0.0104$. Since $\widehat F^{\mathrm{RSP}}(0)=0.5171$, the estimated quantiles of its limiting distribution
\[
\int_0^{0.5171}B(x)_+\,dx+\int_{0.5171}^{1}B(x)_-\,dx
\]
are
 
\begin{center}
\begin{tabular}{ccccccc}
\hline
Quantile & 0.1 & 0.5 & 0.9 & 0.95 & 0.975 & 0.99\\
\hline
Value & 0.0408 & 0.1400 & 0.2926 & 0.3419 & 0.3860 & 0.4342\\
\hline
\end{tabular}
\end{center}
 
Hence, the data are compatible with the null hypothesis, the corresponding $p$-value being $0.988$. This limiting distribution was derived for independent samples. Since our samples are paired and dependent, we have also computed $p$-values by means of a moving block bootstrap of the pairs $(e_t^{\mathrm{RSP}},e_t^{\mathrm{SPLV}})$, with block length $10$ and $2000$ replicates, applying the statistic to the centered process $\sqrt{n/2}\,\big[(F_n^{*\mathrm{RSP}}-F_n^{*\mathrm{SPLV}})-(\widehat F^{\mathrm{RSP}}-\widehat F^{\mathrm{SPLV}})\big]$, where $F_n^{*\mathrm{RSP}}$ and $F_n^{*\mathrm{SPLV}}$ denote the empirical distribution functions of the bootstrap sample. This procedure mimics the distribution of the statistic at the boundary of the null hypothesis and also accounts for the serial dependence of daily returns. The resulting $p$-value is $0.971$, which leads to the same conclusion.
 
Since the non-rejection of a null hypothesis does not establish it, we also test the reverse hypothesis
\[
H_0:\; E^{\mathrm{SPLV}}\preceq_{\textup{bd}}E^{\mathrm{RSP}}.
\]
The observed value of the statistic is $1.6945$. Since $\widehat F^{\mathrm{SPLV}}(0)=0.5346$, the estimated quantiles of the corresponding limiting distribution are
 
\begin{center}
\begin{tabular}{ccccccc}
\hline
Quantile & 0.1 & 0.5 & 0.9 & 0.95 & 0.975 & 0.99\\
\hline
Value & 0.0401 & 0.1397 & 0.2951 & 0.3412 & 0.3870 & 0.4375\\
\hline
\end{tabular}
\end{center}
 
The corresponding $p$-value is below $0.001$, and so is the block bootstrap $p$-value, providing strong evidence against the reverse ordering. Taken together, both tests support
\[
E^{\mathrm{RSP}}\preceq_{\textup{bd}}E^{\mathrm{SPLV}}.
\]

Notice that the distribution functions for the active returns are continuous at the origin. In that case, Theorem \ref{symmetriccopula} provides that a symmetric copula of the bivariate random vector ensures that  the bidirectional stochastic order implies the joint one. Therefore, let us check the symmetry of the dependence structure. To this end, we consider the null hypothesis
\[
H_0:\; C(u,v)=C(v,u), \qquad (u,v)\in[0,1]^2,
\]
and apply the nonparametric exchangeability test proposed by Genest et al.~(2012), as implemented in the Python library \texttt{copulae}. The resulting $p$-value is $0.371$. A randomization test based on the maximum of $|C_n(u,v)-C_n(v,u)|$, where $C_n$ denotes the empirical copula, leads to a $p$-value of $0.305$. Hence, the data are compatible with the exchangeability of the copula.
 
Since the data support the bidirectional order $E^{\mathrm{RSP}}\preceq_{\textup{bd}}E^{\mathrm{SPLV}}$ and provide no evidence against the exchangeability of the copula, they are consistent with
\[
E^{\mathrm{RSP}}\preceq_{\mathrm{bd:j}}E^{\mathrm{SPLV}}.
\]
Hence, from the perspective of the joint bidirectional stochastic order, the equal-weight strategy entails a smaller benchmark-relative risk than the low-volatility strategy.
 
\begin{figure}[ht]
\centering
\includegraphics[width=0.6\textwidth]{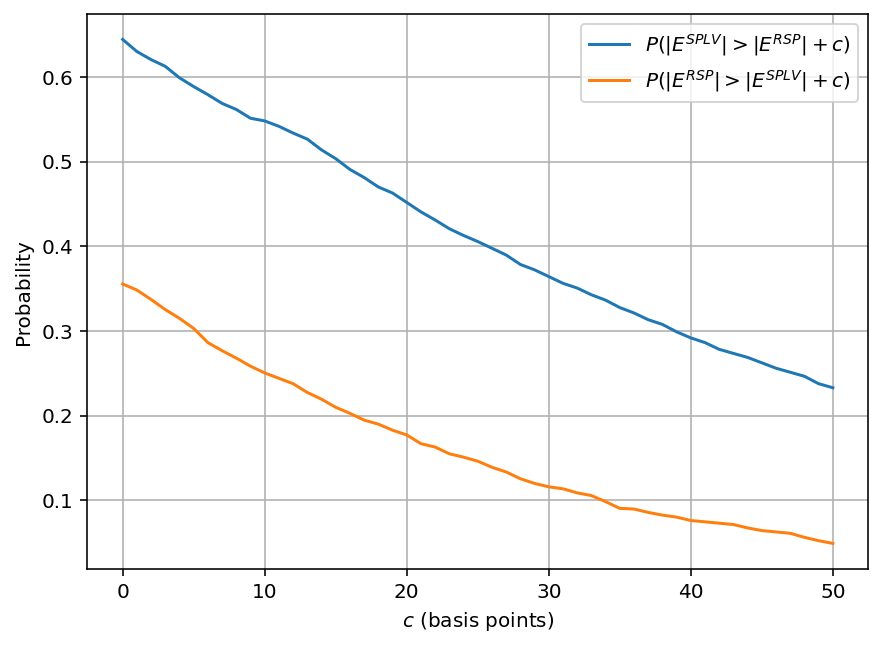}
\caption{Empirical probabilities that one fund deviates from the S\&P~500 at least $c$ basis points more than the other, as functions of $c$.}
\label{fig:daily}
\end{figure}

The joint order also admits a direct interpretation in terms of the daily behaviour of both
funds, which is not available from the univariate order. Indeed, by Corollary
\ref{dailyinterpretation}, $E^{\mathrm{RSP}}\preceq_{\mathrm{bd:j}}E^{\mathrm{SPLV}}$ implies
\[
P\big(|E^{\mathrm{RSP}}|>|E^{\mathrm{SPLV}}|+c\big)\le
P\big(|E^{\mathrm{SPLV}}|>|E^{\mathrm{RSP}}|+c\big),\qquad \text{for all } c\ge 0,
\]
that is, on a given trading day, the probability that RSP deviates from the market index at
least $c$ more than SPLV does not exceed the probability of the opposite event, whatever the
threshold $c$. These comparisons involve the joint behaviour of both active
returns, and the bidirectional stochastic order does not ensure them in general, as Example
\ref{strictexample} shows. In our sample, $|e_t^{\mathrm{RSP}}|<|e_t^{\mathrm{SPLV}}|$ holds on $64.4\%$ of the trading days, and the difference between both empirical proportions is $0.289$, with 95\% block bootstrap confidence interval $[0.224, 0.349]$. Figure~\ref{fig:daily} displays the empirical counterparts of both probabilities as functions of $c$, for $c$ between $0$ and $50$ basis points. The probability that SPLV deviates at least $c$ more than RSP exceeds the probability of the opposite event for every threshold considered, the smallest difference being $0.184$, attained at $c=50$ basis points. Moreover, the 95\% simultaneous block bootstrap confidence band for this difference, of half-width $0.072$, does not contain zero.
 
Finally, let us discuss the robustness of the above conclusions. First, under the bidirectional order and the continuity of the distribution functions at the origin, $F^{\mathrm{RSP}}(0)=F^{\mathrm{SPLV}}(0)$ must hold. The estimates $\widehat F^{\mathrm{RSP}}(0)=0.517$ and $\widehat F^{\mathrm{SPLV}}(0)=0.535$ are compatible with this condition, since McNemar's exact test applied to the signs of the paired observations yields a $p$-value of $0.304$. Second, all the conclusions remain unchanged when the year 2020, which includes the market crash of March 2020, is removed from the sample ($n=1005$): the block bootstrap $p$-values of the two bidirectional tests are $0.966$ and below $0.001$, the $p$-values of the exchangeability tests are $0.408$ and $0.377$, and the difference between the proportions of days on which each fund deviates less from the index is $0.387$.

\section{Conclusions}

In this paper, we have introduced the joint bidirectional stochastic order, a bivariate extension of the bidirectional stochastic order that incorporates the dependence structure of the random variables under comparison. As in the case of other joint stochastic orders, the proposed order coincides with its univariate counterpart when the variables are independent, while providing a more informative comparison whenever dependence is present.

Several characterizations of the new order have been established. In particular, we have shown that it admits an equivalent characterization in terms of a non-stochastic partial order on the plane, leading to alternative formulations based on preserving mappings, upper sets and stochastic couplings. We have also investigated its relationship with existing stochastic orders, proving that it is stronger than the univariate bidirectional stochastic order and that it coincides with the joint usual stochastic order when the random variables are nonnegative. Those relations reinforce the idea of concentration of probability around the origin. 
In addition, conditions on the copula of a bivariate random vector, which imply the joint bidirectional order whenever the bidirectional order is satisfied, are also stated. When the copula is symmetric, the joint and the univariate bidirectional orders are the same order.

The proposed order preserves the natural interpretation of the bidirectional stochastic order as a comparison of concentration around a reference value, while extending this interpretation to situations where the variables are dependent. This provides a richer framework for comparing random quantities in applications where the dependence structure carries relevant information.

Finally, the financial application illustrates how the proposed methodology can be used to compare the tracking errors of index funds by taking into account both their marginal behaviour and their dependence. More generally, the joint bidirectional stochastic order may prove useful in many other areas where concentration around a target value is the main criterion of comparison, including quality control, medicine, engineering, forecasting and risk management.

\paragraph{Funding:} This work was supported by Spanish Ministry of Science and
Innovation [grant number MCIU-22-PID2021-123461NB-C22] and the Spanish Ministry of Science, Innovation and Universities [grant number PID2022-137396NB-I00], funded by MICIU/AEI/10.13039/501100011033.

\paragraph{Acknowledgements.} María Concepción López-Díaz and Julio Mulero\break would like to dedicate this manuscript to the memory of their co-author Miguel López-Díaz, who passed away too soon. His valuable ideas have been key for the development of this manuscript.

{\small 
\end{document}